\documentclass{ifacconf}

\usepackage{natbib}
\usepackage{amsmath,amssymb}
\usepackage{graphicx}
\usepackage{url}

\newcommand{\imag}{\mathrm{i}}
\renewcommand{\Re}{\operatorname{Re}}

\newcommand{\argmin}{\mathop{\rm arg~min}\limits}

\newcommand{\R}{\mathbb{R}}
\newcommand{\Z}{\mathbb{Z}}

\usepackage{mathtools}
\usepackage{arydshln}

\usepackage{xcolor}

\usepackage{comment}
\usepackage{algorithmic}
\usepackage{algorithm}

\usepackage{stfloats}

\makeatletter
\def\@begintheorem#1#2{%
  \@IEEEtmpitemindent\itemindent
  \topsep 0pt\rmfamily\trivlist%
  \item[]\textit{\indent #1\ #2:\ }\itemindent\@IEEEtmpitemindent
}
\def\@opargbegintheorem#1#2#3{%
  \@IEEEtmpitemindent\itemindent
  \topsep 0pt\rmfamily\trivlist%
  \item[]\textit{\indent #1\ #2\ (#3):\ }\itemindent\@IEEEtmpitemindent
}
\def\@endtheorem{\endtrivlist\unskip}
\makeatother

\newtheorem{definition}{Definition}
\newtheorem{assumption}[definition]{Assumption}
\newtheorem{lemma}[definition]{Lemma}

\newtheorem{theorem}[definition]{Theorem}
\newtheorem{corollary}[definition]{Corollary}
\newtheorem{remark}[definition]{Remark}

\usepackage[most]{tcolorbox}

\usepackage[prependcaption,colorinlistoftodos]{todonotes}

\definecolor{fblightblue}{RGB}{220,235,250}

\usetikzlibrary{decorations.pathmorphing, arrows.meta, calc}

\newcommand{\nstate}{n_x}
\newcommand{\ninput}{p}

\begin{document}
\begin{frontmatter}

\title{An Implicit Lur'e Framework\\for IQC Analysis of Regularized MPC\thanksref{footnoteinfo}} 

\thanks[footnoteinfo]{Francesco Bullo's work was supported in part by AFOSR project FA9550-22-1-0059.}

\author[TCRDL]{Ryotaro Shima} 
\author[TCRDL]{Teruki Kato} 
\author[UCSB]{Francesco Bullo}

\address[TCRDL]{Toyota Central R\&D Labs., Inc., Yokomichi 41-1, Nagakute, Aichi 480-1192 Japan (e-mail: \{ryotaro.shima, teruki.kato.tg\}@mosk.tytlabs.co.jp).}
\address[UCSB]{Department of Mechanical Engineering and Center for
  Control, Dynamical Systems, and Computation, University of California,
  Santa Barbara, CA 93106-5070, USA (e-mail: bullo@ucsb.edu).}

\begin{abstract}
We use integral quadratic constraints (IQCs) to analyze implicit Lur'e systems arising in model predictive control (MPC) with nonlinear regularizers.
Given an IQC multiplier for the gradient of the regularizer, we construct an IQC multiplier for the solution mapping of the optimal control problem.
In barrier-based MPC, we demonstrate that the proposed systematic procedure recovers the multipliers obtained heuristically in the literature.
Potential extensions include using the full-block Zames--Falb multipliers for repeated regularizers, treating quadratic programs and slope-restricted nonlinearities, and characterizing exponential decay rates via linear matrix inequalities.
\end{abstract}


\end{frontmatter}

\section{Introduction}

\subsection{Context and motivation}

Closed-loop stability of model predictive control (MPC) has been studied extensively \citep{mayne2000constrained,mayne2014model,rawlings2017model,grune2017nonlinear}.
For linear plants with quadratic costs and polyhedral constraints, stability is guaranteed by a terminal equality constraint \citep{kwon1977modified,keerthi1988optimal}, by a terminal cost from the linear quadratic regulator together with a terminal set that is invariant under the corresponding LQR feedback \citep{sznaier1987suboptimal,rawlings1993stability,scokaert1998constrained}, or by a sufficiently long horizon \citep{primbs2000feasibility,grimm2005model,boccia2014stability}.
In this setting, the value function is continuous \citep{bemporad2002explicit}, which makes the closed loop inherently robust \citep{limon2009input}.
These properties may be lost in nonlinear MPC \citep{grimm2004examples}, so closed-loop stability has to be analyzed for each regularizer, as done for barrier-based MPC by \citet{wills2004barrier} and \citet{feller2017relaxed}.

We focus on an alternative approach based on integral quadratic constraints (IQCs) \citep{megretski1997system}.
In the Lur'e formulation, the solution mapping of the optimal control problem acts as a static nonlinearity in feedback with the plant.
Existing results provide IQCs for the solution mapping in specific MPC formulations \citep{heath2007zames,heathli2010,petsagkourakis2021robust}, whereas a systematic procedure for deriving such IQCs from the regularizer is lacking.

\citet{shima2026regularized} studied the contractivity of the closed-loop dynamics for a linear plant under MPC with a quadratic cost augmented with a nonlinear regularizer, reformulating the closed loop as an implicit Lur'e system, which is a linear system whose input is the solution of an algebraic equation involving a static nonlinearity.
This paper develops an IQC analysis of implicit Lur'e systems by constructing IQCs for the solution mapping of this algebraic equation from IQCs for the nonlinearity, enabling IQC analysis of regularized MPC.

\subsection{Prior work}
\label{sec:prior_work}

One application of IQCs in MPC is to describe the uncertainty of the plant in robust MPC.
\citet{schwenkel2023model} used $\rho$-hard IQCs to analyze the error dynamics of tube-based MPC under a given pre-stabilizing feedback and to determine the tube size.
\citet{schwenkel2025output} extended this approach to output feedback using finite-horizon IQCs with a terminal cost \citep{scherer2018stability}.

Another line of research, which is relevant to this paper, constructs IQCs for the solution mapping of MPC.
\citet{primbs2001analysis} derived quadratic constraints on the solution mapping of MPC from the Karush--Kuhn--Tucker (KKT) conditions.
\citet{heath2007zames} showed that the solution mapping of the quadratic program in input-constrained MPC satisfies IQCs described by Zames--Falb multipliers, and \citet{heathli2010} improved the multipliers for structured input constraints.
\citet{petsagkourakis2021robust} extended the IQC approach to barrier-based MPC.
These constructions exploit the structure of each optimization problem individually, rather than the properties of the regularizer.

The contractivity analysis of implicit Lur'e systems in \citet{shima2026regularized} can be viewed as an IQC analysis with static multipliers, while the use of a broader class of multipliers, including dynamic ones, remains unexplored for implicit Lur'e systems.

\subsection{Contributions}

In this paper, we present a framework for IQC-based analysis of implicit Lur'e systems.
The contribution of this work is twofold.
First, we construct IQCs for the solution mapping from IQCs for the gradient of the regularizer with respect to the input sequence.
Second, we use the proposed framework to analyze the barrier-based MPC setting studied in \citet{petsagkourakis2021robust} and interpret their IQC multipliers from the perspective of implicit Lur'e analysis.

\subsection{Organization}

Section~\ref{sec:preliminaries} reviews IQC theory, formulates regularized MPC, and defines an implicit Lur'e system.
Section~\ref{sec:iqc_analysis} presents the main result, showing that an IQC for the nonlinearity of the implicit Lur'e system systematically generates an IQC multiplier for its solution mapping.
Section~\ref{sec:barrier} applies the proposed scheme to barrier-based MPC, shows that it recovers the multipliers of \citet{petsagkourakis2021robust}, and discusses potential extensions.
Section~\ref{sec:conclusion} concludes the paper.

\subsection{Notation}

$I_n$ denotes the $n\times n$ identity matrix.
For matrices (or vectors) $X_1,\dots,X_p$ with the same number of columns, $\operatorname{col}(X_1,\dots,X_p)$ denotes the matrix obtained by stacking them vertically.
$\operatorname{blkdiag}(X_1,\dots,X_p)$ denotes the block-diagonal matrix with diagonal blocks $X_1,\dots,X_p$, which need not be square.
For a function $f:\R^d\to\R\cup\{+\infty\}$, $\operatorname{dom}f\coloneqq\{\zeta:\ f(\zeta)<+\infty\}$ denotes its effective domain, and $\operatorname{int}S$ denotes the interior of a set $S$.
For a differentiable function $f$, $\nabla f$ denotes its gradient.
The imaginary unit is denoted by $\imag$.
$\ell_2^n$ denotes the space of sequences $x=(x_k)_{k\ge0}$ with $x_k\in\R^n$ and $\sum_{k\ge0}\|x_k\|^2<\infty$, and $\hat x(e^{\imag\omega})\coloneqq\sum_{k\ge0}x_ke^{-\imag\omega k}$ denotes the discrete-time Fourier transform of $x\in\ell_2^n$.
For a bounded measurable matrix-valued function $M(e^{\imag\omega})$, $M^\ast(e^{\imag\omega})$ denotes its conjugate transpose, and we write $z=e^{\imag\omega}$ for brevity.

\section{Preliminaries}
\label{sec:preliminaries}

\subsection{IQC theory}

\begin{definition}
Let $\Delta:\operatorname{dom}\Delta\to\R^{n_w}$ be a static mapping, where $\operatorname{dom}\Delta\subset\R^{n_v}$, and let $\Pi(e^{\imag\omega})$ be a bounded measurable Hermitian matrix-valued function.
The mapping $\Delta$ \emph{satisfies the IQC} described by the \emph{multiplier} $\Pi$ if, for any $v\in\ell_2^{n_v}$ and $w\in\ell_2^{n_w}$ satisfying $v_k\in\operatorname{dom}\Delta$ and $w_k=\Delta(v_k)$ for all $k\ge0$, the following inequality holds \citep{megretski1997system}:
\begin{align}
   \label{eq:iqc_frequency}
   \int_{-\pi}^{\pi}
   \begin{bmatrix}\hat v(e^{\imag\omega})\\ \hat w(e^{\imag\omega})\end{bmatrix}^\ast
   \Pi(e^{\imag\omega})
   \begin{bmatrix}\hat v(e^{\imag\omega})\\ \hat w(e^{\imag\omega})\end{bmatrix}
   d\omega\ge0.
\end{align}
\end{definition}

\subsection{Regularized MPC}

Consider a discrete-time linear time-invariant system
\begin{align}
   x(t+1)=Ax(t)+Bu(t),
   \label{eq:system}
\end{align}
where $x\in\R^{n_x}$, $u\in\R^{n_u}$, $A\in\mathbb R^{n_x\times n_x}$, and $B\in\mathbb R^{n_x\times n_u}$.
At each time $t$, \emph{regularized MPC} solves the following finite-horizon optimal control problem (OCP) with the initial state $x=x(t)$:
\begin{subequations}
   \label{eq:mpc_ocp}
   \begin{align}
      \label{eq:mpc_ocp_cost}
      &\hspace{-1.55cm}
      \begin{aligned}
         \min_{U\in\mathbb R^{Nn_u}}\quad
         &\frac12\sum_{h=1}^{N}
         \bigl(x_h^\top Q x_h+u_h^\top R u_h\bigr)\\
         &+\frac12 x_{N+1}^\top Q_{\rm f} x_{N+1}
         +V_{\rm reg}(X,U)
      \end{aligned}
      \\
      \text{s.t.}\quad
      \label{eq:mpc_ocp_dynamics}
      &x_{h+1}=Ax_h+Bu_h,\quad h=1,\dots,N,\\
      &x_1=x,\\
      &U=\operatorname{col}(u_1,\dots,u_N)\in\mathbb R^{Nn_u},\\
      &X=\operatorname{col}(x_2,\dots,x_{N+1})\in\mathbb R^{Nn_x},
   \end{align}
\end{subequations}
where $N\in\mathbb N$ is the prediction horizon, and $Q,Q_{\rm f}\in\mathbb R^{n_x\times n_x}$ and $R\in\mathbb R^{n_u\times n_u}$ are the state, terminal, and input cost matrices, respectively.
We call $V_{\rm reg}(X,U)\in\mathbb R\cup\{+\infty\}$ the \emph{regularizer}.\footnote{
   Although \citet{shima2026regularized} consider time-varying regularizers $V_{\rm reg}(X,U,t)$, we restrict our attention to regularizers that depend only on $(X,U)$ for the IQC analysis.
}

Substituting \eqref{eq:mpc_ocp_dynamics} into \eqref{eq:mpc_ocp_cost}, we obtain the following optimization problem parametrized by the state $x$:
\begin{align}
   \label{eq:mpc_condensed}
   \min_{U\in\mathbb R^{Nn_u}}\quad
   \frac12 U^\top D U + U^\top C x + V_{\rm reg}(\bar{A}x + \bar{B}U,U),
\end{align}
where
\begin{subequations}
   \label{eq:mpc_matrices}
   \begin{align}
      &\bar A\coloneqq\operatorname{col}(A,A^2,\dots,A^N),\\
      &\bar B\coloneqq\begin{bmatrix}
         B&0&\cdots&0\\
         AB&B&\cdots&0\\
         \vdots&\vdots&\ddots&\vdots\\
         A^{N-1}B&A^{N-2}B&\cdots&B
      \end{bmatrix},\\
      &\bar Q\coloneqq\operatorname{blkdiag}(Q,\dots,Q,Q_{\rm f}),\quad
      \bar R\coloneqq I_N\otimes R,\\
      &C\coloneqq\bar B^\top\bar Q\bar A,\quad
      D\coloneqq\bar R+\bar B^\top\bar Q\bar B,
   \end{align}
\end{subequations}
with $\bar A\in\mathbb R^{Nn_x\times n_x}$ and $\bar B\in\mathbb R^{Nn_x\times Nn_u}$.
Let
\begin{align}
   \label{eq:phi}
   \Phi(X,U)\coloneqq
   \bar B^\top\nabla_X V_{\rm reg}(X,U)
   +\nabla_U V_{\rm reg}(X,U).
\end{align}
By the chain rule, $\Phi(\bar Ax+\bar BU,U)$ is the gradient of the function $U\mapsto V_{\rm reg}(\bar Ax+\bar BU,U)$.
Then the closed-loop dynamics under the regularized MPC is described by
\begin{subequations}
   \label{eq:closed_loop}
   \begin{align}
      x(t+1)&=Ax(t)+BE_1U(t),
      \label{eq:closed_loop_state}\\
      0&=Cx+DU+\Phi(\bar Ax+\bar BU,U),
      \label{eq:closed_loop_implicit}
   \end{align}
\end{subequations}
where \eqref{eq:closed_loop_implicit} is the first-order optimality condition for \eqref{eq:mpc_condensed} and
\begin{align}
   E_1\coloneqq[I_{n_u}\ 0]\in\mathbb R^{n_u\times Nn_u}.
   \label{eq:Pi1}
\end{align}

\begin{assumption}[Positive definiteness of $D$]
   \label{asm:regularizer_differentiable}
   The matrix $D$ in \eqref{eq:mpc_matrices} is positive definite, i.e., $D\succ0$.
\end{assumption}
Assumption~\ref{asm:regularizer_differentiable} holds if $Q\succeq0$, $Q_{\rm f}\succeq0$, and $R\succ0$.

\subsection{Implicit Lur'e systems}

The formulation of regularized MPC in \eqref{eq:closed_loop} naturally leads us to consider the \emph{implicit Lur'e system}:
\begin{subequations}
   \label{eq:implicit_lure}
   \begin{align}
      x(t+1)&=Ax(t)+Bu(t),
      \label{eq:implicit_lure_state}\\
      0&=Cx+Du+\Phi(Fx+Gu),
      \label{eq:implicit_lure_implicit}
   \end{align}
\end{subequations}
where $x\in\R^{\nstate}$ is the state, $u\in\R^{\ninput}$ is the input, $A\in\R^{\nstate\times\nstate}$, $B\in\R^{\nstate\times\ninput}$, $C\in\R^{\ninput\times\nstate}$, $D\in\R^{\ninput\times\ninput}$, $F\in\R^{r\times\nstate}$, and $G\in\R^{r\times\ninput}$ are constant matrices, and $\Phi:\operatorname{dom}\Phi\to\R^{\ninput}$ is a function defined on an open set $\operatorname{dom}\Phi\subset\R^{r}$.
The input $u$ satisfies \eqref{eq:implicit_lure_implicit} at each time step.
The closed-loop system \eqref{eq:closed_loop} is a special case of \eqref{eq:implicit_lure} with $\ninput=Nn_u$, where $BE_1$ is taken as $B$, $U$ as $u$, $F=\operatorname{col}(\bar A,0)$, $G=\operatorname{col}(\bar B,I_{Nn_u})$, and $\Phi=G^\top\nabla V_{\rm reg}$.

\section{IQC analysis of implicit Lur'e systems}
\label{sec:iqc_analysis}

\begin{assumption}[Well-posedness]
   \label{asm:well_posedness}
   For any $x\in\R^{\nstate}$, there exists a unique $u$ satisfying \eqref{eq:implicit_lure_implicit}.
\end{assumption}

\begin{remark}[Well-posedness for regularized MPC]
   \label{rem:well_posedness_mpc}
   For regularized MPC, let $V_{\rm reg}$ be a convex closed proper function that is differentiable on its open domain, and let problem~\eqref{eq:mpc_condensed} have a finite optimal value for each~$x$.
   Then, Assumption~\ref{asm:well_posedness} holds under Assumption~\ref{asm:regularizer_differentiable}.
   See \citet[Lemma~3 and Proposition~3]{shima2026regularized} for details on sufficient conditions for well-posedness.
\end{remark}

Given a multiplier $\Pi$ for $\Phi$, we define
\begin{align}
   \Pi_T(e^{\imag\omega})&\coloneqq T^\top\Pi(e^{\imag\omega})T,
   \label{eq:PiZ}\\
   T&\coloneqq\begin{bmatrix}F&G\\-C&-D\end{bmatrix}\in\R^{(r+\ninput)\times(\nstate+\ninput)}.
   \label{eq:Z}
\end{align}
Since $T$ is a constant real matrix, $\Pi_T$ is also a bounded measurable Hermitian matrix-valued function.
By the equation~\eqref{eq:implicit_lure_implicit}, the matrix $T$ maps each pair $(x,u^\ast(x))$ to a pair $(v,\Phi(v))$ with $v\in\operatorname{dom}\Phi$, which allows the IQC for $\Phi$ to be transferred to an IQC for $u^\ast$ as in the following theorem.

\begin{theorem}[IQC for $u^\ast$ from IQC for $\Phi$]
   \label{thm:iqc_solution_map}
   Under Assumption~\ref{asm:well_posedness}, let $u^\ast(x)$ be the unique solution of the equation~\eqref{eq:implicit_lure_implicit}.
   If $\Phi$ satisfies the IQC described by the multiplier $\Pi$, then $u^\ast$ satisfies the IQC described by $\Pi_T$.
\end{theorem}

\begin{pf}
   Take any $x\in\ell_2^{\nstate}$ and $u\in\ell_2^{\ninput}$ satisfying $u_k=u^\ast(x_k)$ for all $k\ge0$.
   Define the filtered output $q$ as
   \begin{align}
      q=
      \begin{bmatrix}v\\ w\end{bmatrix}
      \coloneqq\begin{bmatrix}Fx+Gu\\ -Cx-Du\end{bmatrix}
      =T\begin{bmatrix}x\\u\end{bmatrix}.
      \label{eq:filtered_output}
   \end{align}
   The discrete-time Fourier transform of $q$ is given by
   \begin{align}
      \hat q=
      \begin{bmatrix}\hat v\\ \hat w\end{bmatrix}
      =T\begin{bmatrix}\hat x\\\hat u\end{bmatrix}.
      \label{eq:filtered_output_dtft}
   \end{align}
   The equation~\eqref{eq:implicit_lure_implicit} implies
   \begin{align}
      v_k\in\operatorname{dom}\Phi,\qquad w_k=\Phi(v_k)\qquad(\forall k\ge0).
      \label{eq:w_phi_v}
   \end{align}
   Since $v,w\in\ell_2$, substituting \eqref{eq:filtered_output_dtft} into the IQC for $\Phi$ described by $\Pi$ yields the IQC for $u^\ast$ described by $\Pi_T$.
   \qed
\end{pf}

\section{Example: barrier-based MPC}
\label{sec:barrier}

In this section, we consider the barrier-based MPC formulation studied in \citet{petsagkourakis2021robust} and show that our construction recovers their multipliers.
We also discuss possible extensions of the proposed IQC construction.

\subsection{Problem setting}

We consider the optimization problem \eqref{eq:mpc_condensed} with a regularizer that depends only on the input sequence and decomposes into $N_L$ groups:
\begin{align}
   V_{\rm reg}(X,U)=\mu\sum_{i=1}^{N_L}\beta_i(\bar L_iU),\qquad\mu>0,
   \label{eq:barrier_reg}
\end{align}
where $\bar L_i\in\R^{r_i\times Nn_u}$ ($i=1,\dots,N_L$) satisfy
\begin{align}
   \label{eq:orthonormal_groups}
   \bar L_i\bar L_i^\top=I_{r_i},\qquad\bar L_i\bar L_j^\top=0\quad(\forall j\ne i),
\end{align}
and $\beta_i:\R^{r_i}\to\R\cup\{+\infty\}$; see \citet{wills2004barrier} and \citet{feller2017relaxed} for examples of $\beta_i$.
\citet{petsagkourakis2021robust} consider the following class of barrier functions; see Definition~1 and Lemma~V.1 therein.

\begin{assumption}[Barrier]
   \label{asm:barrier}
   There exists $m\ge0$ such that the following hold for each $i$.
   \begin{enumerate}
      \renewcommand{\theenumi}{\roman{enumi}}
      \item $\beta_i$ is a convex closed proper function whose domain $\operatorname{dom}\beta_i$ is open and contains $0$.
      \item $\beta_i$ is differentiable on $\operatorname{dom}\beta_i$ and $\nabla\beta_i(0)=0$.
      \item \label{asm:barrier_strong_convexity}
      $\beta_i-\tfrac m2\|\cdot\|^2$ is convex.
   \end{enumerate}
\end{assumption}

Let $\theta\coloneqq-Cx$ and consider
\begin{align}
   \phi(\theta)\coloneqq\argmin_{U}\ \tfrac12U^\top DU-\theta^\top U+\mu\sum_{i}\beta_i(\bar L_iU),
   \label{eq:barrier_solution_map}
\end{align}
which is (8) of \citet{petsagkourakis2021robust} with $H=D$ and $B(U)=\sum_i\beta_i(\bar L_iU)$.
The gradient of the regularizer with respect to $U$ is
\begin{align}
   \label{eq:barrier_gradient}
   \Phi(U)&\coloneqq\mu\sum_{i=1}^{N_L}\bar L_i^\top\nabla\beta_i(\bar L_iU),\\
   \label{def:dom_phi}
   \operatorname{dom}\Phi&=\{U:\ \bar L_iU\in\operatorname{dom}\beta_i\ (\forall i\in \{1,\dots,N_L\})\},
\end{align}
where $\operatorname{dom}\Phi$ is open and contains $0$.
The optimality condition for \eqref{eq:barrier_solution_map} is
\begin{align}
   \label{eq:barrier_optimality}
   0=-\theta+DU^\ast+\Phi(U^\ast).
\end{align}
Note that \eqref{eq:barrier_optimality} is of the form~\eqref{eq:closed_loop_implicit}.
Since $\theta=-Cx$, the closed loop~\eqref{eq:closed_loop} is the Lur'e system $x(t+1)=Ax(t)+BE_1\phi(-Cx(t))$, which motivates \citet{petsagkourakis2021robust} to construct IQCs for the mapping $\phi$.
In this section, we will construct the IQC multipliers of $\phi$ using that of $\Phi$ defined in \eqref{eq:barrier_gradient}.

\begin{remark}[Well-posedness]
   \label{rem:well_posedness}
   Under Assumptions~\ref{asm:regularizer_differentiable} and \ref{asm:barrier}, the objective of~\eqref{eq:barrier_solution_map} is finite at $U=0$, so, as in Remark~\ref{rem:well_posedness_mpc}, \eqref{eq:barrier_optimality} satisfies Assumption~\ref{asm:well_posedness}.
   Since $\Phi$ is monotone, $\phi$ is Lipschitz with constant $1/\lambda_{\min}(D)$, where $\lambda_{\min}(D)>0$ is the minimum eigenvalue of $D$.
   Moreover, $\phi(0)=0$ since $\Phi(0)=0$.
   Hence $\phi$ defines a bounded operator on $\ell_2^{Nn_u}$ with gain at most $1/\lambda_{\min}(D)$.
\end{remark}

\begin{remark}[Input constraints]
   As in \S VI.C of \citet{petsagkourakis2021robust}, the regularizer \eqref{eq:barrier_reg} includes the barriers for staged and box constraints.
   For staged constraints, which are imposed separately at each stage, we take $\bar L_h=[0\ \cdots\ I_{n_u}\ \cdots\ 0]$, which selects $u_h$ from $U$.
   For box constraints, we take $\bar L_i=e_i^\top$ with the $i$th standard basis vector $e_i\in\R^{Nn_u}$, which selects the $i$th entry of $U$.
\end{remark}

\subsection{IQC multipliers for the gradient of the regularizer}

We define the classes of discrete-time SISO O'Shea--Zames--Falb (OZF) multipliers as follows; see also \citet[Definition~3, Remark~4]{petsagkourakis2021robust}.

\begin{definition}
   Let $M(z)=h_0-\sum_{j\ne0}h_jz^{-j}$ with $j\in\Z$ and $h_j\in\R$.
   $M$ belongs to $\mathcal M$ if and only if
   \begin{align}
      \sum_{j\ne0}|h_j|\le h_0.
   \end{align}
   $M$ belongs to $\mathcal M_+$ if and only if
   \begin{align}
      \sum_{j\ne0}|h_j|\le h_0,\quad h_j\ge0\ (j\ne0).
   \end{align}
\end{definition}

\begin{lemma}[OZF multipliers]
   \label{lem:ozf}
   Let $f:\R^d\to\R\cup\{+\infty\}$ be a convex function that is differentiable on $\operatorname{int}\operatorname{dom}f$, which contains $0$, and satisfies $\nabla f(0)=0$.
   Then, for any $M\in\mathcal M_+$ (or any $M\in\mathcal M$ if $f$ is even), the mapping $\nabla f:\operatorname{int}\operatorname{dom}f\to\R^d$ satisfies the IQC described by
   \begin{align}
      \Pi_M (z) \coloneqq \begin{bmatrix}0 & M(z) I_d\\M^\ast(z) I_d & 0\end{bmatrix}.
   \end{align}
\end{lemma}

\begin{pf}
   The gradient of a convex function is cyclically monotone \citep[\S 24]{rockafellar1970convex} and hence satisfies the IQC described by $\Pi_M$ \citep{zames1968stability,safonov2000zames,heath2007zames}; see also \citet[Lemma~VI.1]{petsagkourakis2021robust}.
   \qed
\end{pf}

For each group $i$, take $M_i\in\mathcal M_+$ (or $M_i\in\mathcal M$ if $\beta_i$ is even), and let
\begin{align}
   M_\mathrm{ZF}(z)\coloneqq\sum_{i=1}^{N_L} M_i(z) \bar L_i^\top\bar L_i.
   \label{eq:mzf}
\end{align}

\begin{lemma}[Multiplier for $\Phi$]
   \label{lem:barrier_multiplier}
   Let $M_\mathrm{ZF}(z)$ be defined as in \eqref{eq:mzf}.
   Then, under Assumption~\ref{asm:barrier}, $\Phi$ in \eqref{eq:barrier_gradient} satisfies the IQC described by the multiplier
   \begin{align}
      \Pi_\Phi(z)=\begin{bmatrix}-\mu m\,(M_\mathrm{ZF}(z)+M_\mathrm{ZF}^\ast(z))&M_\mathrm{ZF}(z)\\M_\mathrm{ZF}^\ast(z)&0\end{bmatrix}
      .
      \label{eq:barrier_multiplier}
   \end{align}
\end{lemma}

\begin{pf}
   Take any $v,w\in\ell_2^{Nn_u}$ satisfying $v_k\in\operatorname{dom}\Phi$ and $w_k=\Phi(v_k)$ for all $k\ge0$.
   For each $i$, let $\bar\beta_i\coloneqq\beta_i-\tfrac m2\|\cdot\|^2$, which is convex by (iii) of Assumption~\ref{asm:barrier}, differentiable on the open set $\operatorname{dom}\bar\beta_i=\operatorname{dom}\beta_i\ni0$, and satisfies $\nabla\bar\beta_i(0)=0$.
   By \eqref{eq:orthonormal_groups}, $\bar L_iw=\mu\nabla\beta_i(\bar L_iv)$, which yields $\eta_k=\nabla\bar\beta_i(\zeta_k)$ for all $k\ge0$, where
   \begin{align*}
      \zeta\coloneqq\bar L_iv, \quad
      \eta\coloneqq\mu^{-1}\bar L_i(w-\mu mv).
   \end{align*}
   Moreover, $v_k\in\operatorname{dom}\Phi$ implies $\zeta_k\in\operatorname{dom}\bar\beta_i$.
   Since $\zeta,\eta\in\ell_2$, Lemma~\ref{lem:ozf} yields
   \begin{align*}
      \int_{-\pi}^{\pi}2\Re\,\hat\zeta^\ast M_i\hat\eta\,d\omega\ge0.
   \end{align*}
   Multiplying by $\mu>0$ and summing over $i$, we obtain
   \begin{align*}
      \int_{-\pi}^{\pi}2\Re\sum_i(\bar L_i\hat v)^\ast M_i \bar L_i(\hat w-\mu m\hat v)\,d\omega \ge0,
   \end{align*}
   which is, by \eqref{eq:mzf}, precisely the IQC described by \eqref{eq:barrier_multiplier}.
   \qed
\end{pf}

The (1,1) block of the multiplier~\eqref{eq:barrier_multiplier} is due to the lower slope bound $m$ in (\ref{asm:barrier_strong_convexity}) of Assumption~\ref{asm:barrier}.
For $m=0$, the IQC described by the multiplier~\eqref{eq:barrier_multiplier} is the sum over the groups of the IQCs in Lemma~\ref{lem:ozf}.

\subsection{IQC multipliers for the solution mapping}

\begin{corollary}[Multiplier for $\phi$]
   \label{cor:solution_map_multiplier}
   Suppose Assumptions~\ref{asm:regularizer_differentiable} and \ref{asm:barrier} hold, and let $M_\mathrm{ZF}$ be as in \eqref{eq:mzf}.
   Then $\phi$ in \eqref{eq:barrier_solution_map} satisfies the IQC described by the multiplier
   \begin{align}
      \label{eq:solution_map_multiplier}
      \Pi(z)&=\begin{bmatrix}0&M_\mathrm{ZF}^\ast(z)\\M_\mathrm{ZF}(z)&-(M_\mathrm{ZF}(z)\tilde H+\tilde H M_\mathrm{ZF}^\ast(z))\end{bmatrix},\\
      \tilde H&\coloneqq D+\mu mI_{Nn_u}.\notag
   \end{align}
\end{corollary}

\begin{pf}
   By Remark~\ref{rem:well_posedness}, $\phi$ is the solution mapping of \eqref{eq:barrier_optimality}, which is \eqref{eq:implicit_lure_implicit} with $x\leftarrow\theta$ and $(C,D,F,G)\leftarrow(-I_{Nn_u},D,0,I_{Nn_u})$.
   By Theorem~\ref{thm:iqc_solution_map} and Lemma~\ref{lem:barrier_multiplier}, $\phi$ satisfies the IQC described by
   \begin{align*}
      \begin{bmatrix}0&I_{Nn_u}\\I_{Nn_u}&-D\end{bmatrix}^\top
      \Pi_\Phi(z)
      \begin{bmatrix}0&I_{Nn_u}\\I_{Nn_u}&-D\end{bmatrix},
   \end{align*}
   which equals \eqref{eq:solution_map_multiplier}.
   \qed
\end{pf}

\begin{remark}
   \label{rem:solution_map_multiplier}
   The IQC multiplier \eqref{eq:solution_map_multiplier} coincides with the multiplier in (41) of \citet{petsagkourakis2021robust}.\footnote{
      In the second expression in (41), the (2,2) block $-(\tilde HM_\mathrm{ZF}+M_\mathrm{ZF}^\ast\tilde H)$ should read $-(M_\mathrm{ZF}\tilde H+\tilde HM_\mathrm{ZF}^\ast)$.
   }
   The proposed scheme provides a systematic procedure to construct IQC multipliers for the solution mapping based on the multipliers for the gradient of the regularizer, while the approach in \citet{petsagkourakis2021robust} heuristically constructs the multipliers via KKT conditions.
   In addition, Corollary~\ref{cor:solution_map_multiplier} shows that the IQC multipliers in \citet{petsagkourakis2021robust} can be derived from $\Pi_\Phi$ in \eqref{eq:barrier_multiplier}, which uses only a lower bound of the slope of the regularizer's gradient.
\end{remark}

\subsection{Potential extensions}

While \citet{petsagkourakis2021robust} focus on block-diagonal multipliers for each group as in \eqref{eq:mzf}, we conjecture that full-block multipliers can capture repeated nonlinearities across groups, potentially leading to less conservative results.
In MPC settings, identical regularization terms often appear across different stages or control inputs, leading to repeated nonlinearities in the gradient of the regularizer.
An open and challenging question is whether our construction scheme can recover the multipliers proposed for quadratic programs by \citet{heath2007zames} and \citet{heathli2010}.

Another promising direction is to extend the analysis to nonlinearities whose slopes are bounded \emph{both above and below}, as studied in \citet{zames1968stability,carrasco2018convex}; see also Remark~\ref{rem:solution_map_multiplier}.

Future work could use time-domain IQCs for the solution mappings of the OCP to analyze closed-loop stability.
Following the approach of \citet{lessard2016analysis}, we could use semidefinite programming to certify an exponential decay rate of the closed-loop dynamics.

\section{Conclusion}
\label{sec:conclusion}

We developed an IQC framework for the analysis of implicit Lur'e systems arising in the regularized MPC.
The main result shows that an IQC for the gradient of the regularizer can generate an IQC for the solution mapping of the OCP.
For barrier-based MPC, we demonstrated that the proposed systematic scheme recovers the Zames--Falb multipliers, which \citet{petsagkourakis2021robust} heuristically constructed from the KKT conditions.
Future work includes deriving conditions for closed-loop stability under the regularized MPC, as well as the extensions discussed in Section~\ref{sec:barrier}.

\bibliography{references}

\end{document}